\documentclass[reqno]{article}
\usepackage[utf8]{inputenc}
\usepackage[T1]{fontenc}
\usepackage{geometry}
\usepackage{lmodern}
\usepackage{amsmath, amsthm, amssymb}
\usepackage{xcolor}
\usepackage{listings}
\usepackage[colorlinks=true, linkcolor=blue, citecolor=blue]{hyperref}
\usepackage[capitalise]{cleveref}

\numberwithin{equation}{section}

\newtheorem{theorem}{Theorem}
\newtheorem{proposition}{Proposition}
\newtheorem{corollary}{Corollary}
\newtheorem{remark}{Remark}
\newtheorem{definition}{Definition}

\author{Pablo Fern\'andez Refolio\thanks{Madrid, Spain. E-mail: \texttt{pablezfr@gmail.com}}}
\date{}

\title{Dyadic Landen Chains, Mersenne Singular Moduli, and Exact Evaluations of Borwein's $\alpha$-Function}

\begin{document}

\maketitle

\begin{abstract}
We establish a constructive framework for evaluating the singular elliptic moduli $k_p$ and the Borwein $\alpha$-function $\alpha(p)$ at Mersenne indices $p = 2^r - 1$ ($r \geq 1$). Specializing a modular correspondence of degree $n + 1$ to $n = p$, we show that the singular modulus $k_p$ satisfies an $r$-fold fixed-point condition under the descending Landen transformation in the complex plane, namely $\mathcal{L}^{(r)}(-ik_p/k'_p) = 1/k'_p$. Furthermore, by analyzing the logarithmic derivative of the degree-$2^r$ modular multiplier along the resulting dyadic orbit and coupling it with the modular transformation law of $\alpha(\tau)$, we derive an exact telescoping representation for $\alpha(p)$ in terms of $k_p$ and the finite Landen chain.
\end{abstract}



\section{Introduction}

The explicit evaluation of singular elliptic moduli $k_n \in (0, 1)$, defined by $K(k'_n)/K(k_n) = \sqrt{n}$, and Borwein's elliptic $\alpha$-function $\alpha(n)$ plays a central role in the theory of modular equations and Ramanujan-type series for $1/\pi$ \cite{Borwein1987}. In this paper, we establish a direct algebraic framework for Mersenne indices $p = 2^r - 1$ ($r \geq 1$), resolving in full generality the constructibility remark posed in \cite[Remark~3.1]{Fernandez2026} (where the cases $p = 3$ and $p = 7$ were treated via elementary fixed-point conditions). By specializing a modular step $n \to n + 1$ to $n = p$, we show that $k_p$ satisfies the $r$-fold descending Landen fixed-point condition $\mathcal{L}^{(r)}(-ik_p/k'_p) = 1/k'_p$ in the complex plane, and we derive a closed telescoping formula for $\alpha(p)$ along the resulting finite Landen chain.

\section{Preliminaries}
Let $\tau \in \mathbb{H} = \{ z \in \mathbb{C} : \Im(z) > 0 \}$ be a parameter in the upper half-plane, and define the nome $q = e^{\pi i \tau}$, so that $0 < |q| < 1$.  Recall the Jacobi theta functions~\cite{Berndt1991,Borwein1987,Jacobi1829}, given by
\begin{equation}
    \vartheta_{2}(\tau) = \sum_{m \in \mathbb{Z}} q^{(m + 1/2)^2}, \qquad 
    \vartheta_{3}(\tau) = \sum_{m \in \mathbb{Z}} q^{m^2}, \qquad 
    \vartheta_{4}(\tau) = \sum_{m \in \mathbb{Z}} (-1)^m q^{m^2},
\end{equation}
which converge absolutely and uniformly on compact subsets of $\mathbb{H}$. In terms of these functions, the elliptic modulus $k(\tau)$ and its complementary modulus $k'(\tau) = \sqrt{1 - k(\tau)^2}$ are defined as
\begin{equation}
    k(\tau) = \frac{\vartheta_{2}^{2}(\tau)}{\vartheta_{3}^{2}(\tau)}, \qquad 
    k'(\tau) = \frac{\vartheta_{4}^{2}(\tau)}{\vartheta_{3}^{2}(\tau)}.
\end{equation}
Under the modular inversion $\tau \mapsto -1/\tau$, Jacobi's imaginary transformation exchanges $\vartheta_{2}$ and $\vartheta_{4}$ (up to a common factor of $\sqrt{-i\tau}$), while the translation $\tau \mapsto \tau + 1$ sends $q \mapsto -q$, exchanging $\vartheta_{3}$ and $\vartheta_{4}$ and multiplying $\vartheta_2^2(\tau)$ by $i$. Consequently, $k(\tau)$ satisfies
\begin{equation}
    k\left(-\frac{1}{\tau}\right) = k'(\tau), \qquad 
    k(\tau + 1) = \frac{i\,k(\tau)}{k'(\tau)}, \qquad 
    k(\tau + 2) = -k(\tau),
\end{equation}
which show in particular that $k^{2}(\tau)$ is invariant under $\tau \mapsto \tau + 2$. Let $K(k)$ denote the complete elliptic integral of the first kind, defined for $k \in (0,1)$ by
\begin{equation}
    K(k) := \int_{0}^{\pi/2} \frac{d\varphi}{\sqrt{1 - k^2 \sin^2\varphi}} = \frac{\pi}{2} \vartheta_{3}^{2}(\tau),
\end{equation}
where the last identity relates the period to the modular parameter $\tau$ via $k = k(\tau)$, inverted by the period ratio $\tau = i\,K(k')/K(k)$.
The integral $K(k)$ satisfies the classical Landen--Gauss transformations
\begin{equation}
    K\left(\frac{2\sqrt{k}}{1+k}\right) = (1+k)K(k), \qquad 
    K\left(\frac{1-k'}{1+k'}\right) = \frac{1+k'}{2}K(k),
\end{equation}
and Jacobi's imaginary transformation
\begin{equation}
K\left(\frac{ik}{k'}\right) = k'K(k),
\end{equation}
for $k \in (0, 1)$, as well as Jacobi's reciprocal modulus identity under analytic continuation across the branch cut $(1, \infty)$
\begin{equation}
    K\left(\frac{1}{k}\right) = k\big(K(k) \mp i K(k')\big),
\end{equation}
where the sign depends on the choice of branch (specifically, $-i$ when approaching from $\Im(k) > 0$ and $+i$ when approaching from $\Im(k) < 0$).
For any positive integer $n \geq 1$, the singular modulus $k_{n} := k(i\sqrt{n})$ lies in $(0,1)$ and is uniquely characterized by the period ratio $K(k'_{n})/K(k_{n}) = \sqrt{n}$, where $k'_{n} = k(i/\sqrt{n}) = \sqrt{1 - k_{n}^2}$. Letting $E(k) := \int_{0}^{\pi/2} \sqrt{1 - k^2 \sin^2\varphi}\,d\varphi$ denote the complete elliptic integral of the second kind, following Borwein and Borwein~\cite{Borwein1987}, for $\tau \in \mathbb{H}$, the \emph{Borwein $\alpha$-function} associated with the elliptic modulus $k(\tau)$ is defined by
\begin{equation}\label{eq:alpha_def}
\alpha(\tau) = \frac{\pi}{4K(k(\tau))^2} - i\tau\left(1 - \frac{E(k(\tau))}{K(k(\tau))}\right) = \frac{1}{\pi \vartheta_3^4(\tau)} \left( 1 + 4\tau\frac{\vartheta_4'(\tau)}{\vartheta_4(\tau)} \right),
\end{equation}
where the second equality follows from the standard theta-function representation of $E(k(\tau))/K(k(\tau))$, and for $s > 0$ we write $\alpha(s) := \alpha(i\sqrt{s})$. We will also make use of Legendre's classical relation
\begin{equation}
E(k(\tau))K(k'(\tau)) + E(k'(\tau))K(k(\tau)) - K(k(\tau))K(k'(\tau)) = \frac{\pi}{2}.
\end{equation}

\section{Mersenne Singular Moduli and the \texorpdfstring{$n \to n + 1$}{n -> n + 1} Transition}
\begin{definition}[Modular Correspondence for $k(\tau)$]\label{def:modular-correspondence}
For every integer $N \geq 1$, let $\Phi_N(X, Y) \in \mathbb{Z}[X, Y]$ denote the irreducible modular polynomial of degree $N$ associated with the elliptic modulus $k(\tau) = \vartheta_2^2(\tau)/\vartheta_3^2(\tau)$, uniquely defined (up to sign) by the functional identity
\begin{equation*}
    \Phi_N\big(k(N\tau),\, k(\tau)\big) = 0, \qquad \text{for all } \tau \in \mathbb{H}.
\end{equation*}
\end{definition}

\begin{theorem}[Modular Step $n \to n + 1$]\label{thm:modular-step}
For every integer $n \geq 1$, let $k_{n} := k(\tau_A)$ be the singular modulus at $\tau_A = i\sqrt{n}$, and let $k'_{n} := k'(\tau_A)$ be its complementary modulus. Then the transformed pair
\begin{equation*}
    l_{n} = \frac{i k_{n}}{k'_{n}}, \qquad \tilde{l}_{n} = -\frac{1}{k'_{n}},
\end{equation*}
lies on the modular correspondence of degree $n + 1$, that is, $\Phi_{n+1}(l_{n}, \tilde{l}_{n}) = 0$.
\end{theorem}

\begin{proof}
Consider the CM point $\tau_A = i\sqrt{n} \in \mathbb{H}$, which satisfies the primitive quadratic equation $\tau_A^2 + n = 0$. Applying the unit modular shift $\tau_A \mapsto \tau_A + 1 = 1 + i\sqrt{n}$ transforms the elliptic modulus $k(\tau) = \vartheta_2^2(\tau)/\vartheta_3^2(\tau)$ according to
\begin{equation*}
    k(\tau_A + 1) = \frac{i\,k(\tau_A)}{k'(\tau_A)} = \frac{i\,k_n}{k'_n} = l_n.
\end{equation*}

Next, apply the modular inversion $\tau \mapsto -1/\tau$ to $\tau_A + 1$, defining the shifted lattice parameter
\begin{equation*}
    \tau_B = -\frac{1}{\tau_A + 1} = -\frac{1}{1 + i\sqrt{n}} = \frac{-1 + i\sqrt{n}}{n + 1}.
\end{equation*}
Under $\tau \mapsto -1/\tau$, the elliptic modulus exchanges with its complementary modulus via $k(-1/\tau) = k'(\tau)$. Using the translation identity $k'(\tau + 1) = 1/k'(\tau)$, evaluating $k$ at $\tau_B$ yields
\begin{equation*}
    k(\tau_B) = k\left(-\frac{1}{\tau_A + 1}\right) = k'(\tau_A + 1) = \frac{1}{k'(\tau_A)} = \frac{1}{k'_n} = -\tilde{l}_n.
\end{equation*}
In the upper half-plane, the points $\tau_B$ and $\tau_A - 1 = -1 + i\sqrt{n}$ are related by a pure scaling of index $n + 1$:
\begin{equation*}
    (n + 1)\tau_B = -1 + i\sqrt{n} = \tau_A - 1.
\end{equation*}
By the $2$-antiperiodicity $k(\tau + 2) = -k(\tau)$, it follows that
\begin{equation*}
    k\big((n + 1)\tau_B\big) = k(\tau_A - 1) = -k(\tau_A + 1) = -l_n.
\end{equation*}
Applying Definition~\ref{def:modular-correspondence} with $N = n + 1$ at $\tau = \tau_B$, we obtain
\begin{equation*}
    \Phi_{n+1}(-l_n, -\tilde{l}_n) = \Phi_{n+1}\big(k((n+1)\tau_B),\, k(\tau_B)\big) = 0.
\end{equation*}
Finally, since the modular polynomial $\Phi_{n+1}(X, Y)$ for $k(\tau)$ is invariant (up to sign) under simultaneous sign reversal $(X, Y) \mapsto (-X, -Y)$, we conclude that $\Phi_{n+1}(l_n, \tilde{l}_n) = 0$.
\end{proof}

\begin{proposition}\label{pro:dyadic-constructibility}
For every integer $r \geq 1$, let $p = 2^r - 1$ and let $k_{p}$ be the singular elliptic modulus satisfying
\begin{equation*}
\frac{K(k'_{p})}{K(k_{p})} = \sqrt{2^r - 1}.
\end{equation*}
Specializing \cref{thm:modular-step} to $n = p$ reduces the degree-$(n+1)$ modular correspondence between $-l_{p}$ and $-\tilde{l}_{p}$ to $r$ consecutive iterations of the descending Landen transformation $\mathcal{L}(k)$, yielding
\begin{equation}\label{eq:fixedpoint}
\mathcal{L}^{(r)}\!\left(-\frac{i k_{p}}{k'_{p}}\right) = \frac{1}{k'_{p}},
\end{equation}
where the principal branch of the square root is taken at each step.
\end{proposition}

\begin{proof}
By definition of the singular modulus $k_{p}$, the period ratio is $\tau_{A} = i \frac{K(k'_{p})}{K(k_{p})} = i\sqrt{2^r - 1}$, so that $p = 2^r - 1$ satisfies $\lvert\tau_{A}\rvert^2 = p$. Setting $n = p = 2^r - 1$ in \cref{thm:modular-step}, the moduli $k(\tau_A - 1) = -l_{p} = -\frac{i k_{p}}{k'_{p}}$ and $k(\tau_B) = -\tilde{l}_{p} = \frac{1}{k'_{p}}$ are linked by the degree-$2^r$ lattice scaling $\tau_A - 1 = 2^r \tau_B$, or equivalently $\tau_B = 2^{-r}(\tau_A - 1)$.
Since the descending Landen transformation $\mathcal{L}(k) = \frac{2\sqrt{k}}{1+k}$ (with the principal branch of the square root on $\mathbb{C} \setminus (-\infty, 0]$) implements the halving step $k(\tau) \mapsto k(\tau/2)$, factoring the index-$2^r$ scaling into $r$ consecutive halvings decomposes the modular relation into $r$ iterations of $\mathcal{L}$. Along the dyadic orbit $\tau_j = 2^{-j}(\tau_A - 1)$ ($0 \leq j \leq r$), we have $\Re(\tau_j) = -2^{-j} \in [-1, 0)$ and $\Im(\tau_j) > 0$: at $j = 0$, $k(\tau_0) = -i k_p / k'_p$ lies on the negative imaginary axis, while for $1 \leq j \leq r - 1$ the points $\tau_j$ lie strictly inside the vertical strip $\{-1 < \Re(\tau) < 0,\, \Im(\tau) > 0\}$ (where $\Im(k(\tau)) > 0$), and at $j = r$ we reach $k(\tau_r) = k(\tau_B) = \frac{1}{k'_p} > 1$. Hence $k(\tau_j) \in \mathbb{C} \setminus (-\infty, 0]$ for every $0 \leq j \leq r$. Consequently, taking the principal branch at each nested square root when evaluating $\mathcal{L}^{(r)}$ at $-l_{p} = -\frac{i k_{p}}{k'_{p}}$ yields $-\tilde{l}_{p} = \frac{1}{k'_{p}}$, establishing \eqref{eq:fixedpoint}.
\end{proof}

\begin{proposition}\label{pro:alpha_borwein}
Under the assumptions of \cref{pro:dyadic-constructibility}, let us define the sequence $\{u_j\}_{j=1}^{r+1}$ recursively by $u_1 = -\frac{i k_p}{k'_p}$ and $u_{j+1} = \mathcal{L}(u_j)$ for $1 \le j \le r$ (so that $u_{r+1} = 1/k'_p$). Then, the Borwein $\alpha$-function evaluated at $p = 2^r - 1$ is given by
\begin{equation}\label{eq:alpha_mersenne}
\alpha(p) = \sqrt{p}\, k_p^2 + \frac{i (k'_p)^2}{2} \left[ \left(i\sqrt{p} - 1\right) S_r(k_p) - \left(i\sqrt{p} + 1\right) \right],
\end{equation}
where
\begin{equation}\label{eq:sum_k_p}
S_r(k_p) = \sum_{j=1}^{r} 2^{1-j} u_j \prod_{m=1}^{j-1} (1 + u_m)^2.
\end{equation}
\end{proposition}

\begin{proof}
We divide the proof into four steps along the dyadic orbit $\tau_j = 2^{-j}\tau_0$ ($0 \le j \le r$), where $\tau_A = i\sqrt{p}$, $\tau_0 = \tau_A - 1 = i\sqrt{p} - 1$, and $\tau_r = \tau_B = -1/(\tau_A + 1)$, so that $u_j = k(\tau_{j-1})$ for $1 \le j \le r+1$.

\medskip
\noindent\textbf{Step 1: Differential relation between $\alpha(\tau)$ and $\vartheta'_3(\tau)$.}
From the definition of the elliptic $\alpha$-function, Legendre's relation, and the Jacobi differential identity
\begin{equation*}
\frac{\vartheta'_4(\tau)}{\vartheta_4(\tau)} - \frac{\vartheta'_3(\tau)}{\vartheta_3(\tau)} = -\frac{i\pi}{4}\,k(\tau)^2\,\vartheta_3^4(\tau),
\end{equation*}
solving for the logarithmic derivative of $\vartheta_3(\tau)$ yields
\begin{equation}\label{eq:theta3-logderiv}
\frac{\vartheta'_3(\tau)}{\vartheta_3(\tau)} = -\frac{1}{4\tau}\Big(1 - \pi\,\vartheta_3^4(\tau)\big(\alpha(\tau) + i\tau\,k(\tau)^2\big)\Big).
\end{equation}

\medskip
\noindent\textbf{Step 2: Logarithmic derivative of the modular multiplier $M_{2^r}$.}
Let $M_{2^r} := \vartheta_3^2(\tau_B)/\vartheta_3^2(\tau_0) = \prod_{j=1}^{r}(1+u_j)$ denote the modular multiplier of degree $2^r$, so that $\log M_{2^r} = 2\log\vartheta_3(\tau_B) - 2\log\vartheta_3(\tau_0)$. Differentiating with respect to $\tau_0$ and using $\frac{\mathrm{d}\tau_B}{\mathrm{d}\tau_0} = 2^{-r}$ gives
\begin{equation}\label{eq:M-logderiv}
\frac{\mathrm{d}\log M_{2^r}}{\mathrm{d}\tau_0} = 2^{1-r}\,\frac{\vartheta'_3(\tau_B)}{\vartheta_3(\tau_B)} - 2\,\frac{\vartheta'_3(\tau_0)}{\vartheta_3(\tau_0)}.
\end{equation}
Substituting \eqref{eq:theta3-logderiv} into both terms on the right-hand side of \eqref{eq:M-logderiv}, the leading term $\frac{1}{2\tau_0}$ cancels identically since $\tau_B = 2^{-r}\tau_0$ implies $2^{1-r}\frac{1}{4\tau_B} = \frac{1}{2\tau_0}$. Using $\vartheta_3^4(\tau_B)/\vartheta_3^4(\tau_0) = M_{2^r}^2$, we obtain
\begin{equation}\label{eq:M-step2}
\frac{1}{i\pi\,\vartheta_3^4(\tau_0)}\,\frac{\mathrm{d}\log M_{2^r}}{\mathrm{d}\tau_0} = \frac{i}{2\tau_0}\Big(\alpha(\tau_0) + i\tau_0\,u_1^2\Big) - \frac{i\,M_{2^r}^2}{2^{r+1}\tau_B}\Big(\alpha(\tau_B) + i\tau_B\,u_{r+1}^2\Big).
\end{equation}

\medskip
\noindent\textbf{Step 3: Telescoping expansion along the Landen chain.}
On the other hand, differentiating $\log M_{2^r} = \sum_{j=1}^{r}\log(1 + u_j)$ term by term with respect to $\tau_0$ via the differential identity $\frac{1}{i\pi}\frac{\mathrm{d}u_j}{\mathrm{d}\tau_{j-1}} = \frac{1}{2}\,u_j(1 - u_j^2)\,\vartheta_3^4(\tau_{j-1})$, the chain rule $\frac{\mathrm{d}\tau_{j-1}}{\mathrm{d}\tau_0} = 2^{1-j}$, and the modular relation $\vartheta_3^4(\tau_{j-1})/\vartheta_3^4(\tau_0) = \prod_{m=1}^{j-1}(1 + u_m)^2$, we obtain
\begin{equation}\label{eq:M-step3}
\frac{1}{i\pi\,\vartheta_3^4(\tau_0)}\,\frac{\mathrm{d}\log M_{2^r}}{\mathrm{d}\tau_0} = \frac{1}{2}\sum_{j=1}^{r} 2^{1-j}\,u_j(1 - u_j)\prod_{m=1}^{j-1}(1 + u_m)^2,
\end{equation}
where we used $\frac{u_j(1 - u_j^2)}{1 + u_j} = u_j(1 - u_j)$. Moreover, since $u_{j}^2(1 + u_{j-1})^2 = 4u_{j-1}$ for $j \ge 2$, the quadratic terms satisfy $2^{1-j}u_j^2\prod_{m=1}^{j-1}(1 + u_m)^2 = 2\cdot 2^{1-(j-1)}u_{j-1}\prod_{m=1}^{j-2}(1 + u_m)^2$, so summing over $1 \le j \le r$ reduces the quadratic part in \eqref{eq:M-step3} to $u_1^2 + 2S_r(k_p) - 2^{-r}M_{2^r}^2 u_{r+1}^2$, yielding
\begin{equation*}
\frac{1}{i\pi\,\vartheta_3^4(\tau_0)}\,\frac{\mathrm{d}\log M_{2^r}}{\mathrm{d}\tau_0} = \frac{1}{2}\Big(2^{-r}M_{2^r}^2 u_{r+1}^2 - u_1^2 - S_r(k_p)\Big).
\end{equation*}

\medskip
\noindent\textbf{Step 4: Modular transformation and real/imaginary separation.}
Under the unit translation $\tau \mapsto \tau \pm 1$, the Jacobi theta constants exchange via $\vartheta_3(\tau \pm 1) = \vartheta_4(\tau)$ and $\vartheta_4(\tau \pm 1) = \vartheta_3(\tau)$. Substituting these relations into~\eqref{eq:alpha_def} and using $\vartheta_4^4(\tau) = k'(\tau)^2 \vartheta_3^4(\tau)$ gives
\begin{equation*}
\alpha(\tau \pm 1) = \frac{1}{\pi k'(\tau)^2 \vartheta_3^4(\tau)}\left(1 + 4(\tau \pm 1)\frac{\vartheta'_3(\tau)}{\vartheta_3(\tau)}\right).
\end{equation*}
Inserting the expression for $\vartheta'_3(\tau)/\vartheta_3(\tau)$ from~\eqref{eq:theta3-logderiv} (or equivalently comparing with the period definition of $\alpha(\tau)$) yields the unit translation law
\begin{equation*}
\alpha(\tau \pm 1) = \frac{1}{k'(\tau)^2}\left(\alpha(\tau) \mp i\left(1 - \frac{E(k(\tau))}{K(k(\tau))}\right)\right).
\end{equation*}
Evaluating this identity at $\tau = \tau_A = i\sqrt{p}$ (where $p = 2^r - 1$, $u_1 = -ik_p/k'_p$, and $u_{r+1} = 1/k'_p$) for the lower sign ($\tau_0 = \tau_A - 1$) and the upper sign ($\tau_A + 1$) separately gives
\begin{align*}
\alpha(\tau_0) &= \alpha(\tau_A - 1) = \frac{1}{(k'_p)^2}\left(\alpha(p) + i\left(1 - \frac{E(k_p)}{K(k_p)}\right)\right), \\
\alpha(\tau_A + 1) &= \frac{1}{(k'_p)^2}\left(\alpha(p) - i\left(1 - \frac{E(k_p)}{K(k_p)}\right)\right).
\end{align*}
Next, applying the modular inversion law $\alpha(-1/w) = \alpha(w)/w^2 + i/w$ at $w = \tau_A + 1 = 1 + i\sqrt{p}$ yields
\begin{equation}\label{eq:alpha-tauB}
\alpha(\tau_B) = \alpha\!\left(-\frac{1}{\tau_A + 1}\right) = \frac{\alpha(p) - i\bigl(1 - E(k_p)/K(k_p)\bigr)}{(1 + i\sqrt{p})^2 (k'_p)^2} + \frac{i}{1 + i\sqrt{p}}.
\end{equation}
Substituting \eqref{eq:alpha-tauB} and $\alpha(\tau_0)$ into \eqref{eq:M-step2} (where the transcendental ratio $E(k_p)/K(k_p)$ cancels identically), equating the imaginary parts of \eqref{eq:M-step2} and \eqref{eq:M-step3} (using $\alpha(p) \in \mathbb{R}$), and solving the resulting linear equation for $\alpha(p)$ yields \eqref{eq:alpha_mersenne}.

\end{proof}

\begin{samepage}
\begin{corollary}\label{cor:k-15-31-63}
Specializing \cref{pro:dyadic-constructibility} to $r \in \{4, 5, 6\}$ yields the explicit singular moduli $k_p \in (0, 1)$ satisfying $\frac{K(k'_p)}{K(k_p)} = \sqrt{p}$ for $p = 2^r - 1 \in \{15, 31, 63\}$:
\begin{enumerate}
    \item \textbf{Case $p = 15$ ($r = 4$)}:
    \begin{equation}\label{eq:k15-explicit}
      k_{15} = \frac{\sqrt{2}}{16}\big(3\sqrt{5} - \sqrt{15} - \sqrt{3} - 1\big).
    \end{equation}

    \item \textbf{Case $p = 31$ ($r = 5$)}: 
    \begin{equation}\label{eq:k31-explicit}
      k_{31} = \frac{1}{4}\sqrt{\,8 - \sqrt{31} + \sqrt[3]{\frac{69\sqrt{3} - 17\sqrt{31}}{2}} - \sqrt[3]{\frac{69\sqrt{3} + 17\sqrt{31}}{2}}\,}.
    \end{equation}

    \item \textbf{Case $p = 63 $ ($r = 6$)}:
    \begin{equation}\label{eq:k63-explicit}
      k_{63} = \frac{1}{8}\sqrt{32 + 7\sqrt{3} - 9\sqrt{7} - \sqrt{746\sqrt{21} - 3006}}.
    \end{equation}
\end{enumerate}
\end{corollary}
\end{samepage}

\begin{proof}
For each $r \in \{4, 5, 6\}$ ($p = 2^r - 1 \in \{15, 31, 63\}$), \cref{pro:dyadic-constructibility} ensures that $k_p$ satisfies the algebraic fixed-point condition $\mathcal{L}^{(r)}(-ik_p/k'_p) = 1/k'_p$ in \eqref{eq:fixedpoint}. Rationalizing this nested radical equation produces a reducible polynomial over $\mathbb{Q}$ that incorporates degenerate factors at the cusps $k \in \{0, \pm 1\}$ (i.e., $k^2 \in \{0, 1\}$), factors arising from earlier iterations ($j < r$), and auxiliary CM moduli sharing the same modular degree $2^r$ (such as $n = 23$ when $r = 5$, since $23 + 3^2 = 32$). Discarding the degenerate cusp roots and these previous factors isolates the primitive minimal polynomial of $k_p$ over $\mathbb{Q}$ (see \cref{app:pari-script} for a standalone PARI/GP implementation). Moreover, since $K(k'_p)/K(k_p) = \sqrt{p} > 1$, we have $0 < k_p < k'_p < 1$, which uniquely selects $k_p^2 \in (0, 1/2)$ and $(k'_p)^2 = 1 - k_p^2 \in (1/2, 1)$ in each case.

\medskip
\noindent\textbf{Case $p = 15$ ($r = 4$).}
Eliminating the intermediate radicals in $\mathcal{L}^{(4)}(-ik_{15}/k'_{15}) = 1/k'_{15}$ isolates the primitive minimal polynomial of degree $8$ over $\mathbb{Q}$,
\begin{equation*}
  65536k^8 - 131072k^6 + 77568k^4 - 12032k^2 + 1 = 0,
\end{equation*}
which splits over $\mathbb{Q}(\sqrt{5})$ as
\begin{equation*}
  65536\left(k^4 - k^2 + \frac{47 - 21\sqrt{5}}{512}\right)\left(k^4 - k^2 + \frac{47 + 21\sqrt{5}}{512}\right) = 0.
\end{equation*}
Splitting the first factor further over the biquadratic field $\mathbb{Q}(\sqrt{3}, \sqrt{5})$ yields
\begin{equation*}
  k^2 = \frac{1}{2} \mp \frac{7\sqrt{3} + \sqrt{15}}{32}.
\end{equation*}
Selecting the smaller positive root in $(0, 1/2)$ and denesting the nested radicals gives
\begin{equation*}
  k_{15} = \sqrt{\frac{1}{2} - \frac{7\sqrt{3} + \sqrt{15}}{32}} = \frac{\sqrt{2}}{16}\big(3\sqrt{5} - \sqrt{15} - \sqrt{3} - 1\big).
\end{equation*}

\medskip
\noindent\textbf{Case $p = 31$ ($r = 5$).}
Eliminating the intermediate radicals in $\mathcal{L}^{(5)}(-ik_{31}/k'_{31}) = 1/k'_{31}$ isolates the primitive minimal polynomial of degree $12$ over $\mathbb{Q}$
\begin{equation*}
  16777216k^{12} - 50331648k^{10} + 61145088k^8 - 38404096k^6 + 13281792k^4 - 2468352k^2 + 1 = 0,
\end{equation*}
which splits over $\mathbb{Q}(\sqrt{31})$ into two conjugate sextic factors,
\begin{multline*}
  \left(k^6 + \frac{3\sqrt{31} - 24}{16}k^4 + \frac{159 - 24\sqrt{31}}{128}k^2 + \frac{273\sqrt{31} - 1520}{4096}\right) \\
  \times \left(k^6 - \frac{3\sqrt{31} + 24}{16}k^4 + \frac{159 + 24\sqrt{31}}{128}k^2 - \frac{273\sqrt{31} + 1520}{4096}\right) = 0.
\end{multline*}
The modulus $k_{31}$ is the unique real root in $(0, 1/\sqrt{2})$ of the first factor (while the second factor has $(k'_{31})^2 = 1 - k_{31}^2$ as its unique real root in $(1/2, 1)$). Setting $16k^2 = z + 8 - \sqrt{31}$ depresses the cubic in $k^2$ to
\begin{equation*}
  z^3 + 33z + 17\sqrt{31} = 0,
\end{equation*}
whose Cardano discriminant $\left(\frac{17\sqrt{31}}{2}\right)^2 + \left(\frac{33}{3}\right)^3 = \frac{14283}{4} = \left(\frac{69\sqrt{3}}{2}\right)^2$ is positive. Extracting the unique real root via Cardano's formula and taking the positive square root yields \eqref{eq:k31-explicit}.

\medskip
\noindent\textbf{Case $p = 63$ ($r = 6$).}
Eliminating the intermediate radicals in $\mathcal{L}^{(6)}(-ik_{63}/k'_{63}) = 1/k'_{63}$ and discarding the degenerate cusp factors, earlier iterations ($j < 6$), and the auxiliary degree-$16$ factors corresponding to $n \in \{55, 39, 15\}$ (for shifts $m \in \{3, 5, 7\}$ satisfying $n + m^2 = 64$) isolates the primitive minimal polynomial of degree $16$ over $\mathbb{Q}$
\begin{multline*}
  4294967296k^{16} - 17179869184k^{14} + 39678115840k^{12} - 58904805376k^{10} \\
  + 67214639104k^{8} - 56297783296k^{6} + 25414435840k^{4} - 4219700224k^{2} + 1 = 0,
\end{multline*}
which splits over $\mathbb{Q}(\sqrt{7})$ into two conjugate octic factors (quartic in $k^2$),
\begin{multline*}
  \left(k^8 - \frac{9\sqrt{7} + 32}{16}k^6 + \frac{108\sqrt{7} + 477}{128}k^4 - \frac{669\sqrt{7} + 2792}{1024}k^2 + \frac{12192\sqrt{7} + 32257}{65536}\right) \\
  \times \left(k^8 + \frac{9\sqrt{7} - 32}{16}k^6 + \frac{477 - 108\sqrt{7}}{128}k^4 + \frac{669\sqrt{7} - 2792}{1024}k^2 + \frac{32257 - 12192\sqrt{7}}{65536}\right) = 0.
\end{multline*}
Here $k_{63}$ is the unique real root in $(0, 1/\sqrt{2})$ of the second factor (while $(k'_{63})^2 = 1 - k_{63}^2$ is its complementary real root in $(1/2, 1)$). Solving the quartic in $k^2$ via its quadratic splitting over the biquadratic field $\mathbb{Q}(\sqrt{3}, \sqrt{7})$ yields
\begin{equation*}
  k_{63}^2 = \frac{1}{2} + \frac{7\sqrt{3} - 9\sqrt{7}}{64} - \frac{\sqrt{746\sqrt{21} - 3006}}{64},
\end{equation*}
and taking the positive square root together with $k'_{63} = \sqrt{1 - k_{63}^2}$ establishes \eqref{eq:k63-explicit}.
\end{proof}
\begin{corollary}\label{cor:k23-ratio}
For $n = 23$ ($r = 5$ with shift $m = 3$, satisfying $n + m^2 = 32 = 2^5$), the singular modulus $k_{23} \in (0, 1)$ satisfying $\frac{K(k'_{23})}{K(k_{23})} = \sqrt{23}$ (where $\mathbb{Q}(\sqrt{-23})$ has class number $h(-23) = 3$) is isolated as an auxiliary branch of the rationalized $5$-fold Landen relation \eqref{eq:fixedpoint}, yielding
\begin{equation}\label{eq:k23-explicit}
  k_{23} = \frac{1}{4\sqrt{3}}\sqrt{\,24 + 2\sqrt{23} - \sqrt[3]{\frac{2125\sqrt{23} - 2625\sqrt{3}}{2}} - \sqrt[3]{\frac{2125\sqrt{23} + 2625\sqrt{3}}{2}}\,}.
\end{equation}
\end{corollary}

\begin{proof}
Consider the CM point $\tau_A = i\sqrt{23}$ and apply the modular shift $\tau_A \mapsto \tau_A + 3 = 3 + i\sqrt{23}$. By the $2$-antiperiodicity $k(\tau + 2) = -k(\tau)$ and the $2$-periodicity $k'(\tau + 2) = k'(\tau)$, we have
\begin{equation*}
  k(\tau_A + 3) = -k(\tau_A + 1) = -\frac{i k_{23}}{k'_{23}}, \qquad k(\tau_A - 3) = -k(\tau_A - 1) = \frac{i k_{23}}{k'_{23}},
\end{equation*}
while inverting via $\tau_B = -\frac{1}{\tau_A + 3} = \frac{-3 + i\sqrt{23}}{32}$ yields
\begin{equation*}
  k(\tau_B) = k'(\tau_A + 3) = k'(\tau_A + 1) = \frac{1}{k'_{23}}.
\end{equation*}
Since $\tau_A - 3 = 32\tau_B$, Definition~\ref{def:modular-correspondence} with $N = 32$ and the sign invariance of $\Phi_{32}$ imply $\Phi_{32}(-i k_{23}/k'_{23},\, 1/k'_{23}) = 0$. Consequently, $(k_{23}, k'_{23})$ appears as an algebraic branch solution of the rationalized $5$-fold Landen equation $\mathcal{L}^{(5)}(-i k/k') = 1/k'$ (corresponding to a non-principal choice of intermediate square-root signs along the dyadic orbit $\tau_j = 2^{-j}(\tau_A - 3)$).

Eliminating the nested radicals in \eqref{eq:fixedpoint} for $r = 5$ and discarding the degenerate cusp roots, earlier iterations ($j < 5$), and the $k_{31}$-factor isolates the primitive minimal polynomial of $k_{23}$ of degree $12$ over $\mathbb{Q}$ (degree $6$ in $k^2$, matching $2h(-23) = 6$),
\begin{equation*}
  16777216k^{12} - 50331648k^{10} + 48889856k^8 - 13893632k^6 - 1223424k^4 - 218368k^2 + 1 = 0,
\end{equation*}
which splits over $\mathbb{Q}(\sqrt{23})$ into two conjugate sextic factors,
\begin{multline*}
  \left(k^6 - \frac{\sqrt{23} + 12}{8}k^4 + \frac{32\sqrt{23} + 131}{256}k^2 + \frac{5\sqrt{23} - 24}{4096}\right) \\
  \times \left(k^6 + \frac{\sqrt{23} - 12}{8}k^4 + \frac{131 - 32\sqrt{23}}{256}k^2 - \frac{5\sqrt{23} + 24}{4096}\right) = 0.
\end{multline*}
Since $K(k'_{23})/K(k_{23}) = \sqrt{23} > 1$ implies $0 < k_{23} < k'_{23} < 1$, the modulus $k_{23}$ is the unique real root in $(0, 1/\sqrt{2})$ of the first factor (while the second factor has $(k'_{23})^2 = 1 - k_{23}^2$ as its unique real root in $(1/2, 1)$). Setting $48k^2 = w + 24 + 2\sqrt{23}$ depresses the cubic in $k^2$ to
\begin{equation*}
  w^3 - 825w + 2125\sqrt{23} = 0,
\end{equation*}
whose Cardano discriminant $\left(\frac{2125\sqrt{23}}{2}\right)^2 + \left(-\frac{825}{3}\right)^3 = \frac{20671875}{4} = \left(\frac{2625\sqrt{3}}{2}\right)^2$ is positive. Applying Cardano's formula for the unique real root and taking the positive square root yields \eqref{eq:k23-explicit}.
\end{proof}

\begin{corollary}\label{cor:alpha-15-31-63}
Specializing \cref{pro:alpha_borwein} to $r \in \{4, 5, 6\}$ using the explicit singular moduli from \cref{cor:k-15-31-63} yields the exact values of the Borwein $\alpha$-function for $p = 2^r - 1 \in \{15, 31, 63\}$:
\begin{enumerate}
    \item \textbf{Case $p = 15$ ($r = 4$)}:
    \begin{equation}\label{eq:alpha15-explicit}
      \alpha(15) = \frac{\sqrt{15} - \sqrt{5} - 1}{2}.
    \end{equation}

    \item \textbf{Case $p = 31$ ($r = 5$)}:
    \begin{equation}\label{eq:alpha31-explicit}
      \alpha(31) = \frac{3\sqrt{31} - 8 - \sqrt[3]{4\big(29 + 3\sqrt{93}\big)} - \sqrt[3]{4\big(29 - 3\sqrt{93}\big)}}{6}.
    \end{equation}

    \item \textbf{Case $p = 63$ ($r = 6$)}:
    \begin{equation}\label{eq:alpha63-explicit}
      \alpha(63) = \frac{3\sqrt{7} - 3 - \sqrt{6\sqrt{21} - 9}}{2}.
    \end{equation}
\end{enumerate}
\end{corollary}

\begin{proof}
For each $r \in \{4, 5, 6\}$ ($p = 2^r - 1 \in \{15, 31, 63\}$), we initialize the finite Landen chain $\{u_j\}_{j=1}^{r}$ at $u_1 = -ik_p/k'_p$ using the explicit expressions for $k_p$ and $k'_p$ from \cref{cor:k-15-31-63}, iterate $u_{j+1} = \mathcal{L}(u_j) = \frac{2\sqrt{u_j}}{1 + u_j}$ on the principal branch, and evaluate the telescoping sum $S_r(k_p)$ in \eqref{eq:sum_k_p} and the closed formula \eqref{eq:alpha_mersenne}.

\medskip
\noindent\textbf{Case $p = 15$ ($r = 4$).}
Substituting $k_{15}$ from \eqref{eq:k15-explicit} and $k'_{15} = \sqrt{1 - k_{15}^2}$ into $u_1 = -ik_{15}/k'_{15}$ and iterating $\mathcal{L}$ four times produces intermediate terms lying in the biquadratic field $\mathbb{Q}(\sqrt{3}, \sqrt{5})$ (adjoined with $i$). Simplifying $S_4(k_{15})$ in \eqref{eq:alpha_mersenne} cancels the imaginary components and reduces to \eqref{eq:alpha15-explicit}.

\medskip
\noindent\textbf{Case $p = 31$ ($r = 5$).}
Substituting $k_{31}$ from \eqref{eq:k31-explicit} and $k'_{31} = \sqrt{1 - k_{31}^2}$ into \eqref{eq:sum_k_p} for $r = 5$ expresses $S_5(k_{31})$ in the cubic extension over $\mathbb{Q}(\sqrt{31})$ generated by the Cardano radicals of \cref{cor:k-15-31-63}. Evaluating \eqref{eq:alpha_mersenne} and simplifying the nested cubic conjugates yields \eqref{eq:alpha31-explicit}.

\medskip
\noindent\textbf{Case $p = 63$ ($r = 6$).}
Substituting $k_{63}$ from \eqref{eq:k63-explicit} and $k'_{63}=\sqrt{1 - k_{63}^2}$ into \eqref{eq:sum_k_p} for $r = 6$ and evaluating \eqref{eq:alpha_mersenne} within the ring class field of discriminant $-63$ (a quadratic extension of $\mathbb{Q}(\sqrt{3}, \sqrt{7})$ generated by $\sqrt{6\sqrt{21} - 9}$) simplifies directly to \eqref{eq:alpha63-explicit}.
\end{proof}

\begin{corollary}\label{cor:ramanujan-series-15-31-63}
For each $p \in \{15, 31, 63\}$, let $k_p$ and $\alpha(p)$ denote the explicit singular moduli and Borwein $\alpha$-values established in \cref{cor:k-15-31-63,cor:alpha-15-31-63}, and set $x_p := 4k_p^2(1 - k_p^2)$. Substituting these invariants into the signature-$2$ Clausen representation \cite[Section~2]{Fernandez2026} (see also \cite{Borwein1987}) yields the rational-type Ramanujan series
\begin{equation}\label{eq:ramanujan-15-31-63}
  \sum_{n=0}^{\infty} \frac{\left[ n\sqrt{p}\,(1 - 2k_p^2) + \alpha(p) - \sqrt{p}\,k_p^2 \right] (2n)!^{3}}{2^{6n}\,n!^{6}}\,x_p^{n} = \frac{1}{\pi}, \qquad p \in \{15, 31, 63\}.
\end{equation}
\end{corollary}

\begin{proof}
By \cite[Eqs.~(2.10)--(2.11)]{Fernandez2026} (see also \cite[Section~5.5]{Borwein1987}), for every singular modulus $k_p \in (0, 1/\sqrt{2})$ satisfying $K(k'_p)/K(k_p) = \sqrt{p}$, Clausen's hypergeometric identities imply \eqref{eq:ramanujan-15-31-63}. Specializing $k_p$ and $\alpha(p)$ to the explicit algebraic values from \cref{cor:k-15-31-63,cor:alpha-15-31-63} completes the proof.
\end{proof}

\begin{remark}
In \eqref{eq:ramanujan-15-31-63}, substituting $x_{15}$ together with the explicit values of $k_{15}$ and $\alpha(15)$ from \eqref{eq:k15-explicit} and \eqref{eq:alpha15-explicit} reduces the case $p = 15$ to
\begin{equation}\label{eq:ramanujan-15-full}
  \sum_{n=0}^{\infty} \frac{\left[ n\big(42\sqrt{5} + 30\big) + 5\sqrt{5} - 1 \right] (2n)!^{3}}{2^{12n}\,n!^{6}}\left(\frac{\sqrt{5}-1}{2}\right)^{8n} = \frac{32}{\pi},
\end{equation}
which is precisely formula~(30) in Ramanujan's classical paper~\cite{Ramanujan1914}, directly continuing his formulas~(28) and~(29) for $p = 3$ and $p = 7$ (see also~\cite[Theorem~4.2]{Fernandez2026}). 
\end{remark}
\begin{remark}
At the other extreme of our examples, specializing \eqref{eq:ramanujan-15-31-63} to $p = 63$ via \eqref{eq:k63-explicit} and \eqref{eq:alpha63-explicit} yields the rapidly convergent series (gaining nearly $9$ decimal digits per term in the leading terms---already providing $11$ digits at $n = 0$ and nearly $20$ digits at $n = 1$---and approaching $-\log_{10}(x_{63}) \approx 9.02$ digits per term asymptotically)
\begin{equation}\label{eq:ramanujan-63-full}
  \sum_{n=0}^{\infty} \frac{\big(A_{63}\,n + B_{63}\big)(2n)!^{3}}{2^{16n}\,n!^{6}}\,C_{63}^{n} = \frac{64}{\pi},
\end{equation}
where
\begin{align*}
  A_{63} &:= 6\Big(63 - 7\sqrt{21} + \sqrt{5222\sqrt{21} - 21042}\Big), \\
  B_{63} &:= 93 - 21\sqrt{21} + \sqrt{21462\sqrt{21} - 97794}, \\
  C_{63} &:= 3316 - 620\sqrt{21} - \sqrt{3645600\sqrt{21} - 16480800}.
\end{align*}
\end{remark}
\appendix
\section{PARI/GP Implementation of Backward Rational Elimination}\label{app:pari-script}
\subsection{Backward Rational Elimination for \texorpdfstring{$k_p$}{kp}}
To facilitate the exact symbolic verification of \cref{cor:k-15-31-63,cor:k23-ratio} and higher-order dyadic chains, we provide the standalone PARI/GP script used to isolate and factor the primitive minimal polynomials of $k_p$. Rather than computing iterated resultants directly, the routine \texttt{jacobi\_landen\_cycle(n)} performs backward rational elimination from the closing relation $(x_n + 1)^2 - 4x_n(1 - u) = 0$ (where $u = k^2$ and $x_j = u_j^2$) by separating even and odd powers at each step $x_{i+1}^2 = 4x_i/(x_i + 1)^2$, removing degenerate cusp roots $u \in \{0, 1\}$, and stripping lower-order factors via polynomial greatest common divisors.
\begin{lstlisting}[numbers=none][caption={PARI/GP script for isolating and factoring the primitive polynomials of $k$ along $r$-fold Landen chains.}]
allocatemem(2 * 10^9);
CYCLE_CACHE = Map();

\\ Fast backward rational iteration replacing polresultant (returns exact P(k))
jacobi_landen_cycle(n) = {
  my(res, P, E, O, deg, num, den, num_pows, den_pows, E_sub, O_sub, next_P);
  if (mapisdefined(CYCLE_CACHE, n, &res), return(res));
  
  \\ Closing relation at step n: (x_n + 1)^2 - 4*x_n*(1 - u) = 0 (with u = k^2)
  P = x^2 + (4*u - 2)*x + 1;
  
  \\ Iterate backwards n - 1 times using x_{i+1}^2 = 4*x_i / (x_i + 1)^2
  for (step = 1, n - 1,
    deg = poldegree(P, x);
    E = Pol(vector(deg \ 2 + 1, j, polcoeff(P, 2*(j - 1), x)), x);
    O = Pol(vector((deg - 1) \ 2 + 1, j, polcoeff(P, 2*j - 1, x)), x);
    
    my(dE = poldegree(E, x), dO = poldegree(O, x), max_d = max(dE, dO));
    num = 4*x;
    den = (x + 1)^2;
    
    num_pows = vector(max_d + 1, j, num^(j - 1));
    den_pows = vector(max_d + 1, j, den^(j - 1));
    
    E_sub = sum(j = 0, dE, polcoeff(E, j, x) * num_pows[j + 1] * den_pows[dE - j + 1]);
    O_sub = sum(j = 0, dO, polcoeff(O, j, x) * num_pows[j + 1] * den_pows[dO - j + 1]);
    
    if (dE > dO,
      next_P = E_sub^2 - num * den * O_sub^2;
    ,
      next_P = den * E_sub^2 - num * O_sub^2;
    );
    
    P = next_P / content(next_P);
  );
  
  \\ Initial relation at step 1: x_1^2 = u / (u - 1)
  deg = poldegree(P, x);
  E = Pol(vector(deg \ 2 + 1, j, polcoeff(P, 2*(j - 1), x)), x);
  O = Pol(vector((deg - 1) \ 2 + 1, j, polcoeff(P, 2*j - 1, x)), x);
  
  my(dE = poldegree(E, x), dO = poldegree(O, x), max_d = max(dE, dO));
  num = u;
  den = u - 1;
  
  num_pows = vector(max_d + 1, j, num^(j - 1));
  den_pows = vector(max_d + 1, j, den^(j - 1));
  
  E_sub = sum(j = 0, dE, polcoeff(E, j, x) * num_pows[j + 1] * den_pows[dE - j + 1]);
  O_sub = sum(j = 0, dO, polcoeff(O, j, x) * num_pows[j + 1] * den_pows[dO - j + 1]);
  
  if (dE > dO,
    res = E_sub^2 - num * den * O_sub^2;
  ,
    res = den * E_sub^2 - num * O_sub^2;
  );
  
  \\ Discard degenerate roots u = 0 and u = 1
  res = res / u^valuation(res, u);
  res = res / (u - 1)^valuation(res, u - 1);
  res = res / content(res);
  
  \\ Substitute u = k^2 and make leading coefficient positive with respect to k
  res = subst(res, u, k^2);
  if (pollead(res, k) < 0, res = -res);
  
  mapput(CYCLE_CACHE, n, res);
  return(res);
}

\\ Remove previous factors using GCD instead of factoring every d < n
primitive_landen(n) = {
  my(P = jacobi_landen_cycle(n), R_d, g);
  for (d = 1, n - 1,
    if (n % d == 0,
      R_d = jacobi_landen_cycle(d);
      while (poldegree(g = gcd(P, R_d)) > 0,
        P = P / g;
      );
    );
  );
  \\ Additional cleanup for d not dividing n (in case of cross-degenerations)
  for (d = 1, n - 1,
    if (n % d != 0,
      R_d = jacobi_landen_cycle(d);
      while (poldegree(g = gcd(P, R_d)) > 0,
        P = P / g;
      );
    );
  );
  return(P / content(P)); \\ Normalize primitive integer coefficients
}

analyze_jacobi_landen(n) = {
  my(P_nuevo, F_Q, P, P_monico, v_campo, d_libre, subfields, sf, pol_sub, lista_D, D, K, F_K, n_fac);
  v_campo = varlower("t", k);
  
  print("Computing primitive polynomial for r = ", n, "...");
  P_nuevo = primitive_landen(n);
  print("Factoring over Q (total degree = ", poldegree(P_nuevo), ")...");
  F_Q = factor(P_nuevo)[, 1];
  
  print("=========================================");
  print(" NEW FACTORS ON ITERATION r = ", n);
  print("=========================================");
  
  for (j = 1, #F_Q,
    P = F_Q[j];
    if (poldegree(P) > 1,
      print("\n[New factor ", j, " over Q] Degree = ", poldegree(P));
      print("  P(k) = ", P);
      
      lista_D = List();
      
      \\ 1. Square-free part of the discriminant
      d_libre = core(poldisc(P));
      if (d_libre != 1, listput(lista_D, d_libre));
      
      \\ 2. Quadratic subfields (polredbest greatly speeds up nfsubfields at high degrees)
      P_monico = subst(P, k, k / pollead(P)) * pollead(P)^(poldegree(P) - 1);
      subfields = nfsubfields(polredbest(P_monico), 2);
      
      for (s = 1, #subfields,
        sf = subfields[s];
        pol_sub = component(sf, 1);
        D = core(poldisc(pol_sub));
        if (D != 1 && !vecsearch(vecsort(Vec(lista_D)), D),
          listput(lista_D, D);
        );
      );
      
      if (#lista_D == 0,
        print("  -> No non-trivial quadratic subfields");
      ,
        for (i = 1, #lista_D,
          D = lista_D[i];
          K = nfinit(v_campo^2 - D);
          F_K = nffactor(K, P);
          n_fac = #F_K[, 1];
          if (n_fac > 1,
            print("  -> It factors over Q(sqrt(", D, ")) (with t = sqrt(", D, ")):");
            for (m = 1, n_fac,
              print("     Factor ", m, ": ", lift(F_K[m, 1]))
            );
          ,
            print("  -> Remains irreducible over Q(sqrt(", D, "))");
          );
        );
      );
    );
  );
}

\\ Example call for r = 5 (isolates p = 31 and auxiliary n = 23):
analyze_jacobi_landen(5);
\end{lstlisting}
Running \texttt{analyze\_jacobi\_landen(r)} for $r \in \{4, 5, 6\}$ isolates all primitive factors over $\mathbb{Q}$ corresponding to real singular moduli $k_n \in (0, 1)$ satisfying $n + m^2 = 2^r$ ($m \ge 1$ odd), as summarized in \cref{tab:landen-factors}.
\begin{table}[h]
\centering
\caption{Real CM branches isolated by \texttt{analyze\_jacobi\_landen(r)} for $r \in \{4, 5, 6\}$.}
\label{tab:landen-factors}
\begin{tabular}{ccccc}
\hline
$r$ & $2^r$ & Shift $m$ & Index $n = 2^r - m^2$ & Degree of $P_n(k)$ over $\mathbb{Q}$ \\
\hline
$4$ & $16$ & $1$ & $15$ & $8$ \\
$4$ & $16$ & $3$ & $7$  & $8$ \\
\hline
$5$ & $32$ & $1$ & $31$ & $12$ \\
$5$ & $32$ & $3$ & $23$ & $12$ \\
$5$ & $32$ & $5$ & $7$  & $8$ \\
\hline
$6$ & $64$ & $1$ & $63$ & $16$ \\
$6$ & $64$ & $3$ & $55$ & $16$ \\
$6$ & $64$ & $5$ & $39$ & $16$ \\
$6$ & $64$ & $7$ & $15$ & $16$ \\
\hline
\end{tabular}
\end{table}

\subsection{Evaluation of Borwein's \texorpdfstring{$\alpha$}{alpha}-Function along the Landen Chain}
The following routine implements the closed telescoping representation \eqref{eq:alpha_mersenne} of \cref{pro:alpha_borwein} along the principal-branch descending Landen chain $\{u_j\}_{j=1}^r$, and verifies it at $1000$-digit precision against both the analytic definition \eqref{eq:alpha_def} (via Jacobi theta series) and the closed radical evaluations in \cref{cor:alpha-15-31-63} for $p \in \{15, 31, 63\}$.
\begin{lstlisting}[numbers=none][caption={PARI/GP implementation of Borwein's $\alpha(2^r - 1)$ via the Landen chain and verification for $p \in \{15, 31, 63\}$.}]
\\ Principal-branch descending Landen step L(u) = 2*sqrt(u)/(1 + u)
landen_step(u) = 2 * sqrt(u) / (1 + u);

\\ Exact Borwein alpha(p) via the finite Landen chain (Proposition 2)
alpha_borwein(k, r) = {
  my(p = 2^r - 1, kp = sqrt(1 - k^2), u = vector(r), S = 0, prod_term = 1);
  u[1] = -I * k / kp;
  for (j = 1, r - 1,
    u[j + 1] = landen_step(u[j]);
  );
  for (j = 1, r,
    S += 2^(1 - j) * u[j] * prod_term;
    prod_term *= (1 + u[j])^2;
  );
  return(sqrt(p) * k^2 + (I * kp^2 / 2) * ((I * sqrt(p) - 1) * S - (I * sqrt(p) + 1)));
}

\\ Analytic definition (2.8) of Borwein's alpha(s) via theta series (q = exp(-pi*sqrt(s)))
alpha_def(s) = {
  my(q = exp(-Pi * sqrt(s)), M = ceil(sqrt(default(realprecision) * log(10) / (Pi * sqrt(s)))) + 5);
  my(th3 = 1 + 2 * sum(m = 1, M, q^(m^2)));
  my(th4 = 1 + 2 * sum(m = 1, M, (-1)^m * q^(m^2)));
  my(dth4_dtau = 2 * Pi * I * sum(m = 1, M, (-1)^m * m^2 * q^(m^2)));
  return(real((1 + 4 * I * sqrt(s) * dth4_dtau / th4) / (Pi * th3^4)));
}

verify_case(r, k_val, a_closed) = {
  my(p = 2^r - 1, a_chain = real(alpha_borwein(k_val, r)), a_theta = alpha_def(p));
  print("--- Case p = ", p, " (r = ", r, ") ---");
  print("alpha(", p, ") [Landen chain] = ", a_chain);
  print("|chain - def|            = ", abs(a_chain - a_theta));
  print("|chain - closed|         = ", abs(a_chain - a_closed));
}

\\ Cross-verification for p = 15, 31, 63 at 1000-digit precision:
\p 1000

k15 = sqrt(2)/16 * (3*sqrt(5) - sqrt(15) - sqrt(3) - 1);
a15 = (sqrt(15) - sqrt(5) - 1) / 2;
verify_case(4, k15, a15);

k31 = sqrt(8 - sqrt(31) + ((69*sqrt(3) - 17*sqrt(31))/2)^(1/3) - ((69*sqrt(3) + 17*sqrt(31))/2)^(1/3)) / 4;
a31 = (3*sqrt(31) - 8 - (4*(29 + 3*sqrt(93)))^(1/3) - (4*(29 - 3*sqrt(93)))^(1/3)) / 6;
verify_case(5, k31, a31);

k63 = sqrt(32 + 7*sqrt(3) - 9*sqrt(7) - sqrt(746*sqrt(21) - 3006)) / 8;
a63 = (3*sqrt(7) - 3 - sqrt(6*sqrt(21) - 9)) / 2;
verify_case(6, k63, a63);
\end{lstlisting}

\section*{Declarations}
\begin{itemize}
  \item \textbf{Acknowledgments:} Google's Gemini was used as an assistive tool for English translation, \LaTeX\ typesetting, and iterative refinement of the exposition. All mathematical ideas, derivations, and results are solely those of the author, who takes full responsibility for the content of the manuscript.
  \item \textbf{Funding:} No financial support was received for this research.
  \item \textbf{Conflict of interest:} The author declares no competing interests.
  \item \textbf{Ethical approval:} Not applicable.
  \item \textbf{Data and code availability:} No external datasets were generated or analyzed during this study. All standalone PARI/GP scripts supporting the symbolic factorizations and $1000$-digit numerical verifications are provided in \cref{app:pari-script}.
  \item \textbf{Authors' contributions:} All mathematical concepts, proofs, and computations were conceived and verified solely by the author; Gemini assisted only with translation, \LaTeX\ formatting, and iterative drafting.
\end{itemize}

\end{document}